\documentclass[11pt,a4paper]{amsart}

\usepackage[utf8]{inputenc}
\usepackage[T1]{fontenc}
\usepackage{amsmath,amssymb,amsthm,mathtools}
\usepackage{enumitem}
\usepackage{hyperref}

\theoremstyle{plain}
\newtheorem{theorem}{Theorem}[section]
\newtheorem{proposition}[theorem]{Proposition}

\newtheorem{corollary}[theorem]{Corollary}

\theoremstyle{definition}

\newtheorem{question}[theorem]{Question}

\theoremstyle{remark}
\newtheorem{remark}[theorem]{Remark}

\DeclareMathOperator{\Id}{Id}
\DeclareMathOperator{\End}{End}
\DeclareMathOperator{\Hom}{Hom}
\DeclareMathOperator{\Pic}{Pic}
\DeclareMathOperator{\diag}{diag}
\DeclareMathOperator{\GL}{GL}
\DeclareMathOperator{\sr}{sr}
\DeclareMathOperator{\usr}{usr}
\DeclareMathOperator{\isr}{isr}
\DeclareMathOperator{\ursr}{ursr}
\DeclareMathOperator{\Clr}{Clr}
\DeclareMathOperator{\Ureg}{U_{\mathrm{reg}}}

\begin{document}

\title[Clear Rings and Peirce--Schur Decompositions]{Clear Rings, Unit-Regular Stable Range One, and Peirce--Schur Decompositions}

\author{Oleh Romaniv}
\address{Department Algebra, Topology and Fundamentals of Mathematics, Faculty of Mechanics and Mathematics, Ivan Franko National University of Lviv, 1 Universytetska St., Lviv 79000, Ukraine}
\email{oleh.romaniv@lnu.edu.ua}

\date{}


\begin{abstract}
An element of an associative ring is called clear if it is the sum of a unit-regular element and a unit. We unify clear, G-clean, and unit-clean rings and resolve both open questions posed by Zabavsky, Domsha, and Romaniv (2021). First, we show via $C([0,1],\mathbb{R})$ that a commutative clear ring need not have unit-regular stable range one, while proving that every commutative semilocal clear ring does. Second, we establish the left-right symmetry of unit-regular stable range one for arbitrary associative rings. Third, we strengthen matrix theorems over B\'ezout and elementary divisor domains by removing the zero Jacobson radical hypothesis and extending the characterization of non-trivially clear matrices to all orders $n \ge 2$. We also prove that clear and $2$-good $2 \times 2$ matrices coincide elementwise whenever non-trivial $2 \times 2$ idempotents are similar to $\diag(1,0)$ (so $M_2(\mathbb{Z}[x])$ is not clear). Finally, a Peirce--Schur complement criterion generalizes recent results on matrix rings, Morita contexts with nonzero pairings, clear ideals, and finite direct sums of clear modules, yields a $2 \times 2$ counterexample over $\mathbb{Z}$ for corners and direct summands, and shows that $\mathbb{Z}_{(p)}[G]$ is clear for every prime $p$ and finite abelian group $G$.
\end{abstract}

\maketitle

\section{Introduction and Terminological Unification}

Throughout this paper, $R$ denotes an associative ring with identity $1 \neq 0$. We denote by $U(R)$, $\Id(R)$, and $J(R)$ the group of units, the set of idempotents, and the Jacobson radical of $R$, respectively. Recall that an element $r \in R$ is \emph{von Neumann regular} if $r = rxr$ for some $x \in R$, and \emph{unit-regular} if $r = rur$ for some $u \in U(R)$. We denote the set of all unit-regular elements of $R$ by $\Ureg(R)$. Clearly, $\Id(R) \cup U(R) \cup \{0\} \subseteq \Ureg(R)$, and $\Ureg(R)$ is closed under left and right multiplication by units of $R$.

An element $a \in R$ is called \emph{clean} (Nicholson~\cite{Nic77}) if $a = e + u$ for some $e \in \Id(R)$ and $u \in U(R)$, and \emph{$2$-good} (V\'amos~\cite{Vam05}) if $a = u_1 + u_2$ for some $u_1, u_2 \in U(R)$. Generalizing both classes, Zabavsky, Domsha, and Romaniv~\cite{ZDR21} introduced \emph{clear elements} and \emph{clear rings}: an element $a \in R$ is \emph{clear} if $a = r + u$ for some $r \in \Ureg(R)$ and $u \in U(R)$, and $R$ is a \emph{clear ring} if $\Clr(R) = R$, where $\Clr(R)$ denotes the set of clear elements of $R$. Their primary motivation came from Kaplansky's diagonal reduction problem for full matrices over B\'ezout domains and elementary divisor rings.

A survey of the literature from 2005 through 2026 reveals that the exact same class of elements and rings has been investigated independently under three distinct names:
\begin{enumerate}[label=\textup{(\arabic*)}]
    \item \emph{G-clean rings} (\emph{generalized clean rings}), introduced by Zhang and Tong~\cite{ZT05} in 2005 precisely as rings in which every element is a sum of a unit-regular element and a unit, and further discussed in~\cite{CKZ23};
    \item \emph{Unit-clean rings}, studied in the 2013 master's thesis of Bossaller~\cite{Bos13}, discussed by C\u{a}lug\u{a}reanu~\cite{Cal21}, and recently investigated alongside \emph{unit-exchange rings} by Bossaler and Siddique~\cite{BS26};
    \item \emph{Clear rings}, introduced in~\cite{ZDR21} and further developed in contexts involving graphs~\cite{Mir26}, ring extensions~\cite{Cah26a}, ideals~\cite{CP26}, semirings~\cite{CP25}, modules~\cite{MI26}, and general decomposition hierarchies~\cite{Mim23}.
\end{enumerate}

For completeness and to prevent terminological fragmentation, we record the exact equivalence of these notions.

\begin{proposition}\label{prop:equivalence}
Let $R$ be an associative ring with identity and let $a \in R$. The following statements are equivalent:
\begin{enumerate}[label=\textup{(\roman*)}]
    \item $a$ is clear \textup{(}equivalently, G-clean\textup{)}: $a = r + u$ for some $r \in \Ureg(R)$ and $u \in U(R)$.
    \item $a$ is left unit-clean: $a = ev + u$ for some $e \in \Id(R)$ and $u, v \in U(R)$ \textup{(}equivalently, $av^{-1}$ is clean for some $v \in U(R)$\textup{)}.
    \item $a$ is right unit-clean: $a = wf + u$ for some $f \in \Id(R)$ and $u, w \in U(R)$ \textup{(}equivalently, $w^{-1}a$ is clean for some $w \in U(R)$\textup{)}.
\end{enumerate}
\end{proposition}

\begin{proof}
It is a classical characterization of unit-regularity that $r \in \Ureg(R)$ if and only if $r = ev$ for some $e \in \Id(R)$ and $v \in U(R)$, and symmetrically if and only if $r = wf$ for some $f \in \Id(R)$ and $w \in U(R)$. Indeed, if $rxr = r$ with $x \in U(R)$, then $e := rx$ and $f := xr$ are idempotents satisfying $ev = r$ and $wf = r$ for $v = w = x^{-1} \in U(R)$. Conversely, if $r = ev$ with $e \in \Id(R)$ and $v \in U(R)$, then $rv^{-1}r = evv^{-1}ev = e^2v = ev = r$, so $r \in \Ureg(R)$; the right-handed case is dual. Finally, $a = ev + u \iff av^{-1} = e + uv^{-1}$ with $uv^{-1} \in U(R)$, and $a = wf + u \iff w^{-1}a = f + w^{-1}u$ with $w^{-1}u \in U(R)$.
\end{proof}

\begin{remark}\label{rem:adjacent}
Two adjacent classes should be carefully distinguished from clear rings. First, consider elements of the form $e + r$ with $e \in \Id(R)$ and $r \in \Ureg(R)$ (not to be confused with \emph{UR-rings}, where elements are sums of a unit and a von Neumann regular element). Whenever all idempotents of $R$ are central, every such element $e + r = e + fu$ ($e, f \in \Id(R)$, $u \in U(R)$) is ordinary clean: splitting $R$ along the four pairwise orthogonal central idempotents $ef$, $e(1-f)$, $(1-e)f$, and $(1-e)(1-f)$ reduces $e + fu$ to $ef + uef$ on $efR$, $e(1-f) = 0 + e(1-f)$ on $e(1-f)R$, $u(1-e)f$ on $(1-e)fR$, and $0 = (1-e)(1-f) - (1-e)(1-f)$ on $(1-e)(1-f)R$. By contrast, a commutative clear ring need not be clean: for instance, $\mathbb{Z}_{(3)} \cap \mathbb{Z}_{(5)}$ is $2$-good and hence clear, yet has no non-trivial idempotents and is non-local, so it is not clean. Second, Bossaler and Siddique~\cite{BS26} proved that every clear ring is a \emph{unit-exchange ring}, and constructed an example showing that the inclusion is strict.
\end{remark}

The goal of this paper is fourfold. In Section~\ref{sec:stable-range}, we resolve both Open Question~1 and Open Question~2 from~\cite{ZDR21} concerning unit-regular stable range one. In Section~\ref{sec:matrices}, we remove the redundant condition $J(R) = 0$ from~\cite[Theorem~4]{ZDR21}, repair a logical gap in~\cite[Theorem~5]{ZDR21} by establishing an elementwise equivalence between clear and $2$-good matrices in $M_2(R)$, and extend the characterization of non-trivially clear matrices to $M_n(R)$ for every $n \ge 2$. In Section~\ref{sec:peirce}, we prove a unified Peirce--Schur complement criterion for clear ideals and clear rings that simultaneously strengthens recent theorems on matrix rings, Morita contexts, ideals, and clear modules, while yielding an immediate $2 \times 2$ counterexample over $\mathbb{Z}$ for corners and module direct summands. Finally, in Section~\ref{sec:group-rings}, we clarify the behavior of clear group rings and Dorroh extensions.

\section{Resolution of Open Questions 1 and 2 on Unit-Regular Stable Range One}\label{sec:stable-range}

Following~\cite{ZDR21}, we say that a ring $R$ has \emph{right unit-regular stable range one}, written $\ursr_R(R) = 1$, if whenever $aR + bR = R$ for $a, b \in R$, there exists $r \in \Ureg(R)$ such that $a + br \in U(R)$. Symmetrically, $R$ has \emph{left unit-regular stable range one}, written $\ursr_L(R) = 1$, if $Ra + Rb = R$ implies $a + sb \in U(R)$ for some $s \in \Ureg(R)$. Since $\Ureg(R) \subseteq R$, either condition implies ordinary stable range one ($\sr(R) = 1$). Moreover, if $\ursr_R(R) = 1$, then for any $a \in R$ the equality $aR + (-1)R = R$ yields $r \in \Ureg(R)$ with $a - r = u \in U(R)$, whence $a = r + u \in \Clr(R)$~\cite[Lemma~2]{ZDR21}.

In~\cite[Section~3]{ZDR21}, the authors posed two open questions:
\begin{itemize}
    \item \emph{Open Question 1:} Does a commutative clear ring necessarily have unit-regular stable range one?
    \item \emph{Open Question 2:} Is the property of having unit-regular stable range one left-right symmetric?
\end{itemize}

We first show that Open Question~1 has a negative answer in general.

\begin{theorem}\label{thm:oq1-counterexample}
Let $R = C([0,1], \mathbb{R})$ be the ring of continuous real-valued functions on $[0,1]$. Then $R$ is a commutative $2$-good \textup{(}hence clear\textup{)} ring, whereas $\ursr(R) \neq 1$.
\end{theorem}

\begin{proof}
For every $f \in C([0,1], \mathbb{R})$, consider the decomposition
\[
f = \frac{f + |f| + 1}{2} + \frac{f - |f| - 1}{2}.
\]
For all $t \in [0,1]$, we have $\frac{1}{2}(f(t) + |f(t)| + 1) \ge \frac{1}{2} > 0$ and $\frac{1}{2}(f(t) - |f(t)| - 1) \le -\frac{1}{2} < 0$. Because both continuous summands are nowhere zero on $[0,1]$, they belong to $U(R) \subseteq \Ureg(R)$. Thus $R$ is $2$-good and therefore clear.

On the other hand, define $a, b \in R$ by $a(t) = 2t - 1$ and $b(t) = 4t(1 - t)$ for $t \in [0,1]$. Since
\[
a(t)^2 + b(t) \cdot 1 = (4t^2 - 4t + 1) + (4t - 4t^2) = 1
\]
identically on $[0,1]$, we have $aR + bR = R$. However, for any function $r \in R$ (in particular, any $r \in \Ureg(R)$), the continuous function $g(t) := a(t) + b(t)r(t)$ satisfies $g(0) = -1 < 0$ and $g(1) = 1 > 0$. By the Intermediate Value Theorem, there exists $t_0 \in (0,1)$ such that $g(t_0) = 0$, so $a + br \notin U(R)$. (This also follows from Vaserstein's theorem~\cite{Vas71}, according to which $\sr(C(X,\mathbb{R})) = 1$ if and only if $X$ is strongly zero-dimensional.) Consequently, $\ursr(R) \neq 1$.
\end{proof}

In contrast to Theorem~\ref{thm:oq1-counterexample}, Open Question~1 has an affirmative answer for commutative semilocal rings.

\begin{theorem}\label{thm:oq1-semilocal}
Every commutative semilocal clear ring $R$ has unit-regular stable range one.
\end{theorem}

\begin{proof}
In any commutative ring $R$, two idempotents $e, f \in \Id(R)$ satisfy $(e - f)^3 = e - f$, or equivalently $(e - f)(1 - (e - f)^2) = 0$. If $e - f \in J(R)$, then $1 - (e - f)^2 \in 1 + J(R) \subseteq U(R)$, which forces $e = f$. Hence the canonical reduction map $\Id(R) \to \Id(R/J(R))$ is injective. Since $R$ is commutative semilocal, $R/J(R)$ is a finite direct product of fields, so $\Id(R/J(R))$ is finite and therefore $\Id(R)$ is finite.

Decomposing $1 \in R$ into pairwise orthogonal primitive idempotents yields a direct product decomposition $R \cong R_1 \times \dots \times R_m$, where each $R_i$ is an indecomposable commutative semilocal ring (so $\Id(R_i) = \{0,1\}$). Because ring homomorphisms preserve idempotents and units (and hence unit-regular elements), every homomorphic image of a clear ring is clear; thus each $R_i$ is clear. Fix $i \in \{1,\dots,m\}$.

\emph{Case 1: $R_i$ is local.} If $aR_i + bR_i = R_i$, then either $a \in U(R_i)$, in which case $a + b \cdot 0 = a \in U(R_i)$, or $a \in J(R_i)$, in which case $bR_i = R_i$, so $b \in U(R_i)$ and $a + b \cdot 1 \in J(R_i) + U(R_i) = U(R_i)$. Since $\{0,1\} \subseteq \Ureg(R_i)$, we have $\ursr(R_i) = 1$.

\emph{Case 2: $R_i$ is not local.} Then $R_i$ possesses at least two distinct maximal ideals $M_1$ and $M_2$. Suppose for contradiction that $R_i/M_1 \cong \mathbb{F}_2$. By the Chinese Remainder Theorem, there exists $x \in R_i$ such that $x \equiv 1 \pmod{M_1}$ and $x \equiv 0 \pmod{M_2}$. Because $x \in M_2$, we have $x \notin U(R_i)$. Since $\Id(R_i) = \{0,1\}$, we have $\Ureg(R_i) = U(R_i) \cup \{0\}$. Writing $x = r + u$ with $r \in \Ureg(R_i)$ and $u \in U(R_i)$, we cannot have $r = 0$ (as $x \notin U(R_i)$), so $r \in U(R_i)$. Reducing modulo $M_1$ gives $1 = \bar{x} = \bar{r} + \bar{u} = 1 + 1 = 0$ in $\mathbb{F}_2$, a contradiction.

Thus every residue field $R_i/M$ has cardinality at least $3$. Now let $aR_i + bR_i = R_i$, and let $M_1, \dots, M_k$ be the distinct maximal ideals of $R_i$. For each $j \in \{1,\dots,k\}$, if $b \in M_j$, then $a \notin M_j$ and we set $u_j := 1 + M_j \in (R_i/M_j)^\times$; if $b \notin M_j$, then $|(R_i/M_j)^\times| = |R_i/M_j| - 1 \ge 2$, so we may choose $u_j \in (R_i/M_j)^\times$ distinct from $-(b + M_j)^{-1}(a + M_j)$. By the Chinese Remainder Theorem applied to $R_i/J(R_i) \cong \prod_{j=1}^k R_i/M_j$, there exists $u \in R_i$ with $u + M_j = u_j$ for all $j$. Then $u \in U(R_i)$ and $a + bu \notin M_j$ for all $j$, so $a + bu \in U(R_i)$ (cf.~\cite{GM88}). Since $U(R_i) \subseteq \Ureg(R_i)$, we conclude that $\ursr(R_i) = 1$.

Finally, because $$U\bigl(\prod_{i=1}^m R_i\bigr) = \prod_{i=1}^m U(R_i)\;\text{ and }\; \Ureg\bigl(\prod_{i=1}^m R_i\bigr) = \prod_{i=1}^m \Ureg(R_i),$$ the property $\ursr = 1$ passes to finite direct products, giving $\ursr(R) = 1$.
\end{proof}

\begin{remark}\label{rem:isr-usr}
Recall that $R$ has \emph{idempotent stable range one} ($\isr(R) = 1$, Chen~\cite{Che99}) if $aR + bR = R$ implies $a + be \in U(R)$ for some $e \in \Id(R)$, and \emph{unit stable range one} ($\usr(R) = 1$, Goodearl and Menal~\cite{GM88}) if $aR + bR = R$ implies $a + bu \in U(R)$ for some $u \in U(R)$. The condition $\ursr(R) = 1$ serves as the exact common generalization of $\isr(R) = 1$ and $\usr(R) = 1$:
\[
\isr(R) = 1 \implies \ursr(R) = 1 \Longleftarrow \usr(R) = 1.
\]
Both implications are strict: $\mathbb{F}_2$ satisfies $\isr(\mathbb{F}_2) = 1$ (hence $\ursr(\mathbb{F}_2) = 1$) but $\usr(\mathbb{F}_2) \neq 1$; the semilocal domain $S = \mathbb{Z}_{(3)} \cap \mathbb{Z}_{(5)}$ satisfies $\usr(S) = 1$ (hence $\ursr(S) = 1$) by the proof of Theorem~\ref{thm:oq1-semilocal}, but is not clean and thus fails $\isr(S) = 1$; and the direct product $\mathbb{F}_2 \times S$ satisfies $\ursr(\mathbb{F}_2 \times S) = 1$ while having neither $\isr = 1$ nor $\usr = 1$. Note also that unlike $\isr(R) = 1$, lifting unit-regular elements modulo $J(R)$ is sufficient but not necessary for $\ursr(R) = 1$: in $S = \mathbb{Z}_{(3)} \cap \mathbb{Z}_{(5)}$, the idempotent $(0,1) \in S/J(S) \cong \mathbb{F}_3 \times \mathbb{F}_5$ does not lift to $\Ureg(S) = U(S) \cup \{0\}$.
\end{remark}

In light of Theorems~\ref{thm:oq1-counterexample} and~\ref{thm:oq1-semilocal}, Open Question~1 naturally refines to the following problem.

\begin{question}\label{q:refined-oq1}
Does every commutative clear ring $R$ of stable range one satisfy $\ursr(R) = 1$?
\end{question}

We now turn to Open Question~2 and prove that unit-regular stable range one is left-right symmetric for arbitrary associative rings.

\begin{theorem}\label{thm:oq2-symmetry}
For any associative ring $R$ with identity, the following conditions are equivalent:
\begin{enumerate}[label=\textup{(\roman*)}]
    \item $R$ has right unit-regular stable range one \textup{(}$\ursr_R(R) = 1$\textup{)}.
    \item $\sr(R) = 1$, and for all $p, q \in R$ there exists $r \in \Ureg(R)$ such that $1 + p(q - r) \in U(R)$.
    \item $\sr(R) = 1$, and for all $p, q \in R$ there exists $r \in \Ureg(R)$ such that $1 + (q - r)p \in U(R)$.
    \item $R$ has left unit-regular stable range one \textup{(}$\ursr_L(R) = 1$\textup{)}.
\end{enumerate}
\end{theorem}

\begin{proof}
$\textup{(i)} \Rightarrow \textup{(ii)}$: Since $\Ureg(R) \subseteq R$, condition $\textup{(i)}$ implies $\sr_R(R) = 1$, and hence $\sr(R) = 1$ by Vaserstein's symmetry theorem~\cite{Vas71}. Given arbitrary $p, q \in R$, we have $(1 + pq) \cdot 1 + (-p) \cdot q = 1$, so $(1 + pq)R + (-p)R = R$. By $\textup{(i)}$, there exists $r \in \Ureg(R)$ such that $(1 + pq) + (-p)r = 1 + p(q - r) \in U(R)$.

$\textup{(ii)} \Leftrightarrow \textup{(iii)}$: By Jacobson's lemma, $1 + xy \in U(R) \iff 1 + yx \in U(R)$ for all $x, y \in R$. Applying this to $x = p$ and $y = q - r$ gives the equivalence for the same element $r \in \Ureg(R)$.

$\textup{(iii)} \Rightarrow \textup{(iv)}$: Suppose $Ra + Rb = R$ for $a, b \in R$. Because $\sr(R) = 1$ is left-right symmetric, there exists $z \in R$ such that $w := a + zb \in U(R)$. Multiplying on the left by $w^{-1}$ yields $w^{-1}a = 1 - w^{-1}zb$. Applying $\textup{(iii)}$ to the pair $p = -b$ and $q = w^{-1}z$, we find $r' \in \Ureg(R)$ such that
\[
1 + (w^{-1}z - r')(-b) = 1 - w^{-1}zb + r'b = w^{-1}a + r'b \in U(R).
\]
Set $s := wr'$. Since $r' \in \Ureg(R)$, there exists $v \in U(R)$ with $r'vr' = r'$. Then $vw^{-1} \in U(R)$ and
\[
s(vw^{-1})s = (wr')(vw^{-1})(wr') = wr'vr' = wr' = s,
\]
so $s \in \Ureg(R)$. Finally,
\[
a + sb = a + wr'b = w(w^{-1}a + r'b) \in U(R)
\]
as a product of two units. Hence $\ursr_L(R) = 1$.

$\textup{(iv)} \Rightarrow \textup{(i)}$: Apply the implication $\textup{(i)} \Rightarrow \textup{(iv)}$ to the opposite ring $R^{\mathrm{op}}$, noting that $U(R^{\mathrm{op}}) = U(R)$, $\Ureg(R^{\mathrm{op}}) = \Ureg(R)$, and $a + s \cdot_{\mathrm{op}} b = a + bs$.
\end{proof}

\section{Strengthenings of Matrix Theorems over B\'ezout and Elementary Divisor Domains}\label{sec:matrices}

Recall that a matrix $A \in M_n(R)$ is called \emph{full} if $M_n(R) A M_n(R) = M_n(R)$. Following~\cite{ZDR21}, we call an element $a \in R$ \emph{non-trivially clear} if $a = r + u$ with $r \in \Ureg(R) \setminus (\{0\} \cup U(R))$ and $u \in U(R)$.

In the abstract of~\cite{ZDR21}, the characterization of commutative elementary divisor domains via non-trivially clear $2 \times 2$ full non-singular matrices is stated for arbitrary commutative B\'ezout domains, whereas in the body of~\cite[Theorem~4]{ZDR21} the extra hypothesis $J(R) = 0$ was imposed in order to ensure the non-triviality of an idempotent via a reference to Nicholson. We show that $J(R) = 0$ is completely unnecessary: a non-trivial idempotent in $A M_2(R)$ can be constructed explicitly.

\begin{theorem}\label{thm:bezout-no-J}
Let $R$ be a commutative B\'ezout domain. Then $R$ is an elementary divisor domain if and only if every full non-singular matrix $A \in M_2(R)$ is non-trivially clear.
\end{theorem}

\begin{proof}
$(\Rightarrow)$: Let $R$ be a commutative elementary divisor domain and $A \in M_2(R)$ be a full non-singular matrix. There exist $P, Q \in \GL_2(R)$ such that $PAQ = \diag(d_1, d_2)$ with $d_1 \mid d_2$. Since $A$ is full and $d_1 \mid d_2$, we have $M_2(R) = M_2(R)\diag(d_1, d_2)M_2(R) = M_2(d_1 R)$, whence $d_1 R = R$, so we may assume $d_1 = 1$. Over any ring $R$, we have
\[
\begin{pmatrix} 1 & 0 \\ 0 & d_2 \end{pmatrix} = \underbrace{\begin{pmatrix} 1 & 1 \\ -1 & -1 \end{pmatrix}}_{R_0} + \underbrace{\begin{pmatrix} 0 & -1 \\ 1 & d_2 + 1 \end{pmatrix}}_{V}.
\]
Here $V \in \GL_2(R)$ with $V^{-1} = \begin{pmatrix} d_2 + 1 & 1 \\ -1 & 0 \end{pmatrix}$, $R_0 \neq 0$, $\det(R_0) = 0$ (so $R_0 \notin \GL_2(R)$), and for $W := \begin{pmatrix} -1 & -1 \\ 0 & -1 \end{pmatrix} \in \GL_2(R)$ a direct matrix multiplication gives $R_0 W R_0 = R_0$. Thus $R_0 \in \Ureg(M_2(R)) \setminus (\{0\} \cup \GL_2(R))$, and $A = P^{-1} R_0 Q^{-1} + P^{-1} V Q^{-1}$ is non-trivially clear.

$(\Leftarrow)$: Let $A \in M_2(R)$ be a full non-singular matrix. By hypothesis, $A = R_0 + V$ with $R_0 \in \Ureg(M_2(R)) \setminus (\{0\} \cup \GL_2(R))$ and $V \in \GL_2(R)$. Choose $U \in \GL_2(R)$ such that $R_0 U R_0 = R_0$, and set $E := U R_0$ and $W := U V \in \GL_2(R)$. Then $E^2 = U R_0 U R_0 = U R_0 = E$, while $E \neq 0$ (since $R_0 \neq 0$) and $E \neq I_2$ (since $R_0 \notin \GL_2(R)$). Moreover, $UA = E + W$. Define
\[
G := (I_2 + E W^{-1})(I_2 - E) = (E + W) W^{-1} (I_2 - E) = U A W^{-1} (I_2 - E).
\]
Since $(I_2 - E)E = E - E^2 = 0$, we have $(I_2 - E)(I_2 + E W^{-1}) = I_2 - E$. Consequently,
\[
G^2 = (I_2 + E W^{-1})(I_2 - E)^2 = (I_2 + E W^{-1})(I_2 - E) = G.
\]
Furthermore, $(I_2 - E)G = (I_2 - E)^2 = I_2 - E \neq 0$ (because $E \neq I_2$), so $G \neq 0$; and $GE = (I_2 + E W^{-1})(I_2 - E)E = 0$, whereas $I_2 E = E \neq 0$, so $G \neq I_2$. Hence $G$ is a non-trivial idempotent in $M_2(R)$. Conjugating by $U$, the matrix
\[
H := U^{-1} G U = A W^{-1} (I_2 - E) U \in A M_2(R)
\]
is a non-trivial idempotent in the right ideal $A M_2(R)$. By Dubrovin's criterion~\cite[Theorem~2]{Dub82} (see also~\cite[Proposition~2.1(ii)]{ZDR21}), a commutative B\'ezout domain $R$ is an elementary divisor domain if and only if for every full non-singular matrix $A \in M_2(R)$, the right ideal $A M_2(R)$ contains a non-trivial idempotent. Therefore, $R$ is an elementary divisor domain.
\end{proof}

Next, we address~\cite[Theorem~5]{ZDR21}, which asserts that for a commutative B\'ezout domain $R$, $M_2(R)$ is clear if and only if $M_2(R)$ is $2$-good. In the proof given in~\cite{ZDR21}, it was observed that each matrix $A \in M_2(R)$ is either $2$-good or admits a non-trivial idempotent in $A M_2(R)$, and~\cite[Theorem~4]{ZDR21} was then invoked without verifying that the second alternative holds for \emph{all} full non-singular matrices simultaneously. We close this gap by proving a much stronger, \emph{elementwise} theorem valid over arbitrary (not necessarily commutative) rings whose $2 \times 2$ non-trivial idempotents are similar to $\diag(1,0)$.

\begin{theorem}\label{thm:elementwise-2good}
Let $R$ be an associative ring with identity such that every non-trivial idempotent in $M_2(R)$ is similar to $\diag(1,0)$ \textup{(}in particular, let $R$ be a commutative B\'ezout domain, a non-commutative Ore B\'ezout domain, or a commutative unique factorization domain\textup{)}. Then a matrix $A \in M_2(R)$ is clear if and only if $A$ is $2$-good.
\end{theorem}

\begin{proof}
Since $\GL_2(R) \subseteq \Ureg(M_2(R))$, every $2$-good matrix is clear. (Note that over a commutative UFD, $\Pic(R) = 0$ ensures that every rank-$1$ projective $R$-module is free, while over a commutative or Ore B\'ezout domain every $2$-generated projective submodule of $R^2$ is free of rank~$1$, so in all listed cases every non-trivial idempotent in $M_2(R)$ is similar to $\diag(1,0)$.) Conversely, suppose $A = R_0 + V$ with $R_0 \in \Ureg(M_2(R))$ and $V \in \GL_2(R)$.
\begin{itemize}
    \item If $R_0 \in \GL_2(R)$, then $A$ is already $2$-good.
    \item If $R_0 = 0$, then $A = V \in \GL_2(R)$. Over any ring $R$, the identity matrix decomposes as
    \[
    I_2 = \begin{pmatrix} 1 & 1 \\ -1 & 0 \end{pmatrix} + \begin{pmatrix} 0 & -1 \\ 1 & 1 \end{pmatrix},
    \]
    where the two summands are mutually inverse in $\GL_2(R)$. Multiplying on the right by $V$ shows that $A = V$ is $2$-good.
    \item Suppose $R_0 \notin \{0\} \cup \GL_2(R)$. Then $R_0 = E U$ for a non-trivial idempotent $E \in M_2(R)$ and some $U \in \GL_2(R)$. By hypothesis, $P E P^{-1} = \diag(1,0)$ for some $P \in \GL_2(R)$. Setting $W := P V U^{-1} P^{-1} \in \GL_2(R)$, we obtain
    \[
    P A U^{-1} P^{-1} = \diag(1,0) + W = \bigl(\diag(1,0)W^{-1} + I_2\bigr) W.
    \]
    Write $W^{-1} = \begin{pmatrix} w_{11} & w_{12} \\ w_{21} & w_{22} \end{pmatrix} \in \GL_2(R)$, and put $c := 1 + w_{11}$ and $y := w_{12}$. Then
    \[
    M := \diag(1,0)W^{-1} + I_2 = \begin{pmatrix} c & y \\ 0 & 1 \end{pmatrix}.
    \]
    Multiplying on the left by the elementary unit $L := \begin{pmatrix} 1 & -y \\ 0 & 1 \end{pmatrix} \in \GL_2(R)$ gives
    \[
    LM = \begin{pmatrix} c & 0 \\ 0 & 1 \end{pmatrix} = \begin{pmatrix} c & 1 \\ -1 & 0 \end{pmatrix} + \begin{pmatrix} 0 & -1 \\ 1 & 1 \end{pmatrix}.
    \]
    Both matrices on the right-hand side lie in $\GL_2(R)$ over any ring $R$, with inverses $\begin{pmatrix} 0 & -1 \\ 1 & c \end{pmatrix}$ and $\begin{pmatrix} 1 & 1 \\ -1 & 0 \end{pmatrix}$, respectively. Hence $LM$ is $2$-good, which implies that $M = L^{-1}(LM)$, $P A U^{-1} P^{-1} = MW$, and $A = P^{-1}(MW)PU$ are all $2$-good. \qedhere
\end{itemize}
\end{proof}

\begin{corollary}\label{cor:Z-poly}
The matrix ring $M_2(\mathbb{Z}[x])$ is not a clear ring.
\end{corollary}

\begin{proof}
Since $\mathbb{Z}[x]$ is a commutative unique factorization domain (in particular $\Pic(\mathbb{Z}[x]) = 0$, and in fact every finitely generated projective $\mathbb{Z}[x]$-module is free by the Quillen--Suslin theorem over the PID $\mathbb{Z}$), every non-trivial idempotent in $M_2(\mathbb{Z}[x])$ is similar to $\diag(1,0)$. By Henriksen~\cite{Hen74}, $M_2(\mathbb{Z}[x])$ is not $2$-good. By Theorem~\ref{thm:elementwise-2good}, $M_2(\mathbb{Z}[x])$ is not clear.
\end{proof}

\begin{corollary}\label{cor:bezout-2good}
Let $R$ be a commutative B\'ezout domain. Then $M_2(R)$ is clear if and only if $M_2(R)$ is $2$-good.
\end{corollary}

\begin{proof}
Over a commutative B\'ezout domain, every finitely generated torsion-free module is free, so every idempotent in $M_2(R)$ splits $R^2$ into free summands and is therefore similar to $\diag(1,0)$ when non-trivial. Apply Theorem~\ref{thm:elementwise-2good}.
\end{proof}

We conclude this section by extending the characterization of non-trivially clear matrices from $2 \times 2$ matrices to $n \times n$ matrices for every $n \ge 2$.

\begin{theorem}\label{thm:nxn-nontrivial}
Let $R$ be a commutative elementary divisor domain and let $n \ge 2$. A matrix $A \in M_n(R)$ is non-trivially clear if and only if $A$ is full, i.e., $M_n(R) A M_n(R) = M_n(R)$.
\end{theorem}

\begin{proof}
$(\Leftarrow)$: Since $R$ is an elementary divisor domain, there exist $P, Q \in \GL_n(R)$ such that $PAQ = D = \diag(d_1, d_2, \dots, d_n)$ with $d_1 \mid d_2 \mid \dots \mid d_n$. Because $A$ is full, $M_n(R) D M_n(R) = M_n(R)$, which implies $d_1 R = R$, so $d_1 \in U(R)$. Multiplying $P$ on the left by $\diag(d_1^{-1}, 1, \dots, 1)$, we may assume $d_1 = 1$.

If $n = 2k$ ($k \ge 1$) is even, write $D = \diag(1, d_2) \oplus \diag(d_3, d_4) \oplus \dots \oplus \diag(d_{2k-1}, d_{2k})$. For the first $2 \times 2$ block, use the non-trivial clear decomposition $\diag(1, d_2) = R_{0,1} + U_1$ from the proof of Theorem~\ref{thm:bezout-no-J}. For each subsequent block $\diag(a,b)$, apply Henriksen's $2$-good decomposition~\cite{Hen74}:
\[
\begin{pmatrix} a & 0 \\ 0 & b \end{pmatrix} = \underbrace{\begin{pmatrix} a & 1 \\ -1 & 0 \end{pmatrix}}_{U'_j \in \GL_2(R)} + \underbrace{\begin{pmatrix} 0 & -1 \\ 1 & b \end{pmatrix}}_{U''_j \in \GL_2(R)}.
\]
Then $R_0 := R_{0,1} \oplus U'_2 \oplus \dots \oplus U'_k$ is a direct sum of unit-regular matrices with one nonzero singular block and $k - 1$ invertible blocks, so $R_0 \in \Ureg(M_{2k}(R)) \setminus (\{0\} \cup \GL_{2k}(R))$, while $U := U_1 \oplus U''_2 \oplus \dots \oplus U''_k \in \GL_{2k}(R)$.

If $n = 2k + 1$ ($k \ge 1$) is odd, write $D = \diag(1, d_2, d_3) \oplus \diag(d_4, d_5) \oplus \dots \oplus \diag(d_{2k}, d_{2k+1})$. For the leading $3 \times 3$ block, observe that
\[
\begin{pmatrix} 1 & 0 & 0 \\ 0 & d_2 & 0 \\ 0 & 0 & d_3 \end{pmatrix} = \underbrace{\begin{pmatrix} 0 & 0 & 0 \\ 0 & d_2 & 1 \\ 0 & -1 & 0 \end{pmatrix}}_{R_{0,1}} + \underbrace{\begin{pmatrix} 1 & 0 & 0 \\ 0 & 0 & -1 \\ 0 & 1 & d_3 \end{pmatrix}}_{U_1}.
\]
Here $U_1 \in \GL_3(R)$ with $U_1^{-1} = \begin{pmatrix} 1 & 0 & 0 \\ 0 & d_3 & 1 \\ 0 & -1 & 0 \end{pmatrix}$, while $R_{0,1} \neq 0$, $\det(R_{0,1}) = 0$, and $R_{0,1} W_1 R_{0,1} = R_{0,1}$ for $W_1 = \begin{pmatrix} 1 & 0 & 0 \\ 0 & 0 & -1 \\ 0 & 1 & d_2 \end{pmatrix} \in \GL_3(R)$. Combining $R_{0,1} + U_1$ with Henriksen's $2 \times 2$ blocks on the remaining diagonal entries again gives $D = R_0 + U$ with $R_0 \in \Ureg(M_{2k+1}(R)) \setminus (\{0\} \cup \GL_{2k+1}(R))$ and $U \in \GL_{2k+1}(R)$. In both cases, $A = P^{-1} R_0 Q^{-1} + P^{-1} U Q^{-1}$ is non-trivially clear.

$(\Rightarrow)$: Suppose $A \in M_n(R)$ is not full, so $M_n(R) A M_n(R) \neq M_n(R)$. Then the ideal $I_1(A)$ of $R$ generated by all entries of $A$ is proper, and hence is contained in some maximal ideal $M$ of $R$. Thus $A \equiv 0 \pmod{M}$. Suppose for contradiction that $A = R_0 + U$ with $R_0 \in \Ureg(M_n(R)) \setminus (\{0\} \cup \GL_n(R))$ and $U \in \GL_n(R)$. Reducing modulo $M$ yields $\overline{R_0} = -\overline{U} \in \GL_n(R/M)$, whence $\det(R_0) \notin M$. In particular, $\det(R_0) \neq 0$. Choosing $W \in \GL_n(R)$ with $R_0 W R_0 = R_0$ and taking determinants in the integral domain $R$ gives $\det(R_0)\det(W)\det(R_0) = \det(R_0)$. Cancelling the nonzero element $\det(R_0)$ yields $\det(R_0)\det(W) = 1$, so $\det(R_0) \in U(R)$ and $R_0 \in \GL_n(R)$, a contradiction.
\end{proof}

\section{The Peirce--Schur Criterion for Clear Ideals, Morita Contexts, and Modules}\label{sec:peirce}

Recently, Cahyo et al.~\cite{Cah26a}, Cahyo and Puspita~\cite{CP26}, and Muktiari and Irawati~\cite{MI26} initiated the study of clear ring extensions, clear ideals, and clear modules. Following~\cite{CP26}, a two-sided ideal $I \trianglelefteq R$ is called a \emph{clear ideal} if every element of $I$ is clear in $R$, i.e., $I \subseteq \Clr(R)$; when $I = R$, this reduces to $R$ being a clear ring. Similarly, following~\cite{MI26}, a right $R$-module $M$ is called a \emph{clear module} if $\End_R(M)$ is a clear ring.

In~\cite{Cah26a, CP26, MI26}, the authors restricted attention to central idempotents, Morita contexts with zero pairings, matrix ideals over \emph{clean} ideals, and finite direct sums of mutually orthogonal modules. By adapting the Schur complement technique of Han and Nicholson~\cite{HN01}, we establish a single Peirce decomposition theorem that removes all of these restrictions simultaneously.

\begin{theorem}[Peirce--Schur Criterion]\label{thm:peirce-schur}
Let $R$ be an associative ring with identity, let $e \in \Id(R)$ with $f = 1 - e$, and let $I \trianglelefteq R$ be a two-sided ideal \textup{(}in particular, $I = R$\textup{)}. If $eIe$ is a clear ideal in $eRe$ and $fIf$ is a clear ideal in $fRf$, then $I$ is a clear ideal in $R$.
\end{theorem}

\begin{proof}
If $e = 0$ or $e = 1$, then $I = fIf$ or $I = eIe$ is already clear in $R$. Assume henceforth that $e \notin \{0, 1\}$, so $eRe$ and $fRf$ have nonzero identities $e$ and $f$. Identify $R$ with the Peirce matrix ring $\begin{pmatrix} eRe & eRf \\ fRe & fRf \end{pmatrix}$ and $I$ with $\begin{pmatrix} eIe & eIf \\ fIe & fIf \end{pmatrix}$. Let $x = \begin{pmatrix} a & b \\ c & d \end{pmatrix} \in I$. Since $a \in eIe \subseteq \Clr(eRe)$, there exist $r_1 \in \Ureg(eRe)$ and $u_1 \in U(eRe)$ such that $a = r_1 + u_1$. Let $u_1^{-1} \in eRe$ denote the inverse of $u_1$ in $eRe$, and choose $v_1 \in U(eRe)$ such that $r_1 v_1 r_1 = r_1$.

Because $I$ is a two-sided ideal of $R$, we have $c u_1^{-1} b \in (fIe)(eRe)(eIf) \subseteq fIf$, so the Schur complement $d - c u_1^{-1} b$ belongs to $fIf$. Since $fIf \subseteq \Clr(fRf)$, we may write $d - c u_1^{-1} b = r_2 + u_2$ with $r_2 \in \Ureg(fRf)$ and $u_2 \in U(fRf)$, and choose $v_2 \in U(fRf)$ such that $r_2 v_2 r_2 = r_2$. Then
\[
x = \underbrace{\begin{pmatrix} r_1 & 0 \\ 0 & r_2 \end{pmatrix}}_{R_0} + \underbrace{\begin{pmatrix} u_1 & b \\ c & u_2 + c u_1^{-1} b \end{pmatrix}}_{U}.
\]
Setting $V := \begin{pmatrix} v_1 & 0 \\ 0 & v_2 \end{pmatrix} \in U(R)$, we have $R_0 V R_0 = R_0$, so $R_0 \in \Ureg(R)$. Moreover, since $u_1 u_1^{-1} b = eb = b$ and $c u_1^{-1} u_1 = ce = c$, $U$ factors into a product of three units of $R$:
\[
U = \begin{pmatrix} e & 0 \\ c u_1^{-1} & f \end{pmatrix}\begin{pmatrix} u_1 & 0 \\ 0 & u_2 \end{pmatrix}\begin{pmatrix} e & u_1^{-1} b \\ 0 & f \end{pmatrix} \in U(R),
\]
with explicit inverse
\[
U^{-1} = \begin{pmatrix} e & -u_1^{-1} b \\ 0 & f \end{pmatrix}\begin{pmatrix} u_1^{-1} & 0 \\ 0 & u_2^{-1} \end{pmatrix}\begin{pmatrix} e & 0 \\ -c u_1^{-1} & f \end{pmatrix} \in U(R).
\]
Hence $x \in \Clr(R)$, proving that $I$ is a clear ideal in $R$.
\end{proof}

Theorem~\ref{thm:peirce-schur} immediately yields four broad consequences that strengthen \cite[Propositions~3.11, 3.14, 3.17]{Cah26a}, \cite[Propositions~2.20, 2.21]{CP26}, and the main structural theorems of~\cite{MI26}.

\begin{corollary}\label{cor:matrix-ideals}
Let $T$ be an associative ring with identity and $P \trianglelefteq T$ be a clear ideal in $T$. Then $M_n(P)$ is a clear ideal in $M_n(T)$ for every integer $n \ge 1$. In particular, if $T$ is a clear ring, then $M_n(T)$ is a clear ring for every $n \ge 1$.
\end{corollary}

\begin{proof}
Proceed by induction on $n$, applying Theorem~\ref{thm:peirce-schur} to $R = M_n(T)$, $I = M_n(P)$, and $e = \diag(1, 0, \dots, 0) \in \Id(M_n(T))$, for which $eRe \cong T$, $eIe \cong P$, $fRf \cong M_{n-1}(T)$, and $fIf \cong M_{n-1}(P)$.
\end{proof}

\begin{corollary}\label{cor:morita}
Let $\Lambda_{(\varphi,\psi)} = \begin{pmatrix} T & B \\ C & S \end{pmatrix}$ be an arbitrary Morita context \textup{(}with possibly nonzero pairings $\varphi : B \otimes_S C \to T$ and $\psi : C \otimes_T B \to S$\textup{)}, and let $I = \begin{pmatrix} P & B' \\ C' & Q \end{pmatrix} \trianglelefteq \Lambda_{(\varphi,\psi)}$ be a two-sided ideal. If $P$ is a clear ideal in $T$ and $Q$ is a clear ideal in $S$, then $I$ is a clear ideal in $\Lambda_{(\varphi,\psi)}$. In particular:
\begin{enumerate}[label=\textup{(\roman*)}]
    \item $\Lambda_{(\varphi,\psi)}$ is a clear ring whenever $T$ and $S$ are clear rings;
    \item for every $n \ge 1$, the upper triangular matrix ring $T_n(R)$ is clear if and only if $R$ is clear.
\end{enumerate}
\end{corollary}

\begin{proof}
Apply Theorem~\ref{thm:peirce-schur} with $e = \begin{pmatrix} 1_T & 0 \\ 0 & 0 \end{pmatrix}$ and $f = \begin{pmatrix} 0 & 0 \\ 0 & 1_S \end{pmatrix}$. For $\textup{(ii)}$, inductively apply $\textup{(i)}$ to $T_n(R) \cong \begin{pmatrix} R & R^{n-1} \\ 0 & T_{n-1}(R) \end{pmatrix}$ for $(\Leftarrow)$, and note that $R$ is a homomorphic image of $T_n(R)$ for $(\Rightarrow)$.
\end{proof}

\begin{corollary}\label{cor:clear-modules}
If $M_1, \dots, M_n$ are clear right $R$-modules, then their direct sum $M = \bigoplus_{i=1}^n M_i$ is a clear right $R$-module \textup{(}without any orthogonality assumption $\Hom_R(M_i, M_j) = 0$\textup{)}.
\end{corollary}

\begin{proof}
Set $E := \End_R(M_1 \oplus M_2)$ and let $\pi_1 \in \Id(E)$ be the projection onto $M_1$ along $M_2$. Then $\pi_1 E \pi_1 \cong \End_R(M_1)$ and $(1_E - \pi_1)E(1_E - \pi_1) \cong \End_R(M_2)$ are clear rings, so $E$ is clear by Theorem~\ref{thm:peirce-schur}. The general case follows by induction on $n$.
\end{proof}

In contrast to abelian rings~\cite[Proposition~3.11]{Cah26a}, the converse of Theorem~\ref{thm:peirce-schur} fails dramatically in the non-abelian setting. Whereas constructing a non-clean corner of a clean ring required \v{S}ter's intricate infinite-matrix construction~\cite{Ste12}, for clear rings a $2 \times 2$ matrix ring over $\mathbb{Z}$ suffices, simultaneously answering the direct summand problem of Muktiari and Irawati~\cite{MI26} in the negative.

\begin{proposition}\label{prop:counterexample-corners}
Let $R = M_2(\mathbb{Z})$ and let $e = \diag(1,0) \in \Id(R)$. Then $R$ is a clear ring, whereas the full corner $eRe \cong \mathbb{Z}$ is not clear. Consequently:
\begin{enumerate}[label=\textup{(\roman*)}]
    \item A corner $eRe$ of a non-abelian clear ring $R$ need not be clear;
    \item Being a clear ring is not a Morita invariant;
    \item A direct summand \textup{(}$\mathbb{Z}$\textup{)} of a clear module \textup{(}$\mathbb{Z}^2$\textup{)} need not be a clear module.
\end{enumerate}
\end{proposition}

\begin{proof}
By Henriksen~\cite{Hen74}, $M_2(\mathbb{Z})$ is $2$-good and therefore clear. On the other hand, $eRe \cong \mathbb{Z}$ has $\Ureg(\mathbb{Z}) = \{-1, 0, 1\}$ and $U(\mathbb{Z}) = \{-1, 1\}$, so $\Clr(\mathbb{Z}) = \{-2, -1, 0, 1, 2\} \neq \mathbb{Z}$. Since $e$ is a full idempotent ($ReR = R$), $R$ and $\mathbb{Z}$ are Morita equivalent, establishing $\textup{(i)}$ and $\textup{(ii)}$. Viewing $\mathbb{Z}^2 = \mathbb{Z} \oplus \mathbb{Z}$ as a $\mathbb{Z}$-module gives $\End_{\mathbb{Z}}(\mathbb{Z}^2) \cong M_2(\mathbb{Z})$ (clear) and $\End_{\mathbb{Z}}(\mathbb{Z}) \cong \mathbb{Z}$ (not clear), proving $\textup{(iii)}$.
\end{proof}

We also record a structural property of clear ideals relative to the Jacobson radical.

\begin{proposition}\label{prop:clear-ideal-jacobson}
Let $T$ be an associative ring with identity. If $P \trianglelefteq T$ is a clear ideal, then $P + J(T)$ is also a clear ideal in $T$. Moreover, every clear ideal of $T$ is contained in a maximal clear ideal, and every maximal clear ideal of $T$ contains $J(T)$.
\end{proposition}

\begin{proof}
For any $p \in P$ and $j \in J(T)$, write $p = r + u$ with $r \in \Ureg(T)$ and $u \in U(T)$. Then $p + j = r + (u + j)$, where $u + j = u(1 + u^{-1}j) \in U(T)(1 + J(T)) = U(T)$. Hence $P + J(T) \subseteq \Clr(T)$. Because the union of any chain $\{P_\alpha\}$ of clear ideals is clearly a clear ideal (any element of $\bigcup_\alpha P_\alpha$ lies in some $P_{\alpha_0} \subseteq \Clr(T)$), Zorn's Lemma implies that every clear ideal is contained in a maximal clear ideal $M$. By maximality, $M + J(T) = M$, so $J(T) \subseteq M$.
\end{proof}

\section{Clear Group Rings and Dorroh Extensions}\label{sec:group-rings}

In~\cite[Proposition~3.16]{Cah26a}, it was stated that the Dorroh extension $I(R,B) = R \times B$ 
is clear when $R$ is clear and $byx + byb + xyb = b$ for all $x,y \in R$ and $b \in B$. However, setting $x = y = 0$ in that identity yields $b = 0$, forcing $B = \{0\}$. The natural non-trivial hypothesis is that $B$ be a \emph{radical ring} (i.e., $J(B) = B$, meaning every $b \in B$ admits $b' \in B$ with $b + b' + bb' = b + b' + b'b = 0$) carrying a compatible $(R,R)$-bimodule structure (a non-unital $R$-algebra) so that $I(R,B)$ is an associative unital ring.

\begin{proposition}\label{prop:dorroh}
Let $R$ be a clear ring and let $B$ be a radical ring \textup{(}in particular, a nil ring\textup{)} forming a compatible non-unital $R$-algebra. Then the Dorroh extension $I(R,B)$ is a clear ring.
\end{proposition}

\begin{proof}
Given $(r, b) \in I(R,B)$, write $r = u + v$ with $u \in U(R)$ and $v \in \Ureg(R)$. Then $(r, b) = (u, b) + (v, 0)$. If $vxv = v$ for $x \in U(R)$, then $(v,0)(x,0)(v,0) = (v,0)$ and $(x,0)^{-1} = (x^{-1},0) \in U(I(R,B))$, so $(v,0) \in \Ureg(I(R,B))$. Furthermore, $(u,b) = (u,0)(1, u^{-1}b)$. Since $B$ is a radical ring, $c := u^{-1}b \in B$ possesses a quasi-inverse $c' \in B$, so $(1,c)(1,c') = (1, c' + c + cc') = (1,0) = (1,c')(1,c)$, giving $(u,b) \in U(I(R,B))$.
\end{proof}

Finally, in~\cite[Proposition~3.19]{Cah26a}, group rings were examined only for $G = C_2$ under $2 \in U(R)$ (where $R[C_2] \cong R \times R$). In contrast to clean group rings---for which already $\mathbb{Z}_{(7)}[C_3]$ fails to be clean~\cite{HN01}---clear group rings encompass $\mathbb{Z}_{(p)}[G]$ for \emph{all} primes $p$ and \emph{all} finite abelian groups $G$, while still forcing $G$ to be torsion in the commutative case.

\begin{theorem}\label{thm:group-rings}
Let $R$ be a commutative ring and $G$ be an abelian group.
\begin{enumerate}[label=\textup{(\roman*)}]
    \item If the group ring $R[G]$ is clear, then $G$ is a torsion \textup{(}locally finite\textup{)} group.
    \item For every prime $p$ \textup{(}including $p = 2$\textup{)} and every finite abelian group $G$, the group ring $\mathbb{Z}_{(p)}[G]$ is a clear ring.
\end{enumerate}
\end{theorem}

\begin{proof}
$\textup{(i)}$: Suppose $R[G]$ is clear and let $g \in G$. Choose a maximal ideal $M$ of $R$ and set $F := R/M$; as a homomorphic image of $R[G]$, the group algebra $F[G]$ is clear. Suppose for contradiction that $g$ has infinite order, and consider $x := 1 + g + g^2 \in F[G]$. By Proposition~\ref{prop:equivalence}, $x = ev + u$ for some $e \in \Id(F[G])$ and $u, v \in U(F[G])$. Let $H \le G$ be the subgroup generated by $g$ and the finite supports of $e, v, u, v^{-1}, u^{-1}$. Since $H$ is a finitely generated abelian group containing an element $g$ of infinite order, $H \cong T \times \mathbb{Z}^m$ for some finite group $T$ and $m \ge 1$, where $g$ corresponds to $(t_0, \alpha)$ with $t_0 \in T$ and $\alpha \in \mathbb{Z}^m \setminus \{0\}$. Then $F[H] \cong A[x_1^{\pm 1}, \dots, x_m^{\pm 1}]$, where $A := F[T]$ is a finite-dimensional commutative $F$-algebra. Choose a maximal ideal $\mathfrak{m}$ of $A$, so $K := A/\mathfrak{m}$ is a field. Under the canonical surjection $F[H] \to K[x_1^{\pm 1}, \dots, x_m^{\pm 1}]$, the image $\bar{e}$ is an idempotent in the integral domain $K[x_1^{\pm 1}, \dots, x_m^{\pm 1}]$ (hence $\bar{e} \in \{0,1\}$), while $\bar{v}, \bar{u}$ are units in $K[x_1^{\pm 1}, \dots, x_m^{\pm 1}]$ (hence single monomials $c_1 x^{\beta_1}, c_2 x^{\beta_2}$). Thus $\bar{e}\bar{v} + \bar{u}$ has at most two nonzero monomial terms, whereas the image of $1 + g + g^2$ is $1 + \bar{t}_0 x^\alpha + \bar{t}_0^2 x^{2\alpha}$, which has three distinct nonzero monomial terms since $\alpha \neq 0$ and $\bar{t}_0 \in K^\times$. This contradiction shows that $G$ is torsion.

$\textup{(ii)}$: Since $G$ is finite, $\mathbb{Z}_{(p)}[G]$ is a finitely generated module over the commutative local ring $\mathbb{Z}_{(p)}$, so $p\mathbb{Z}_{(p)}[G] \subseteq J(\mathbb{Z}_{(p)}[G])$ and $\mathbb{Z}_{(p)}[G]/p\mathbb{Z}_{(p)}[G] \cong \mathbb{F}_p[G]$ is finite; hence $\mathbb{Z}_{(p)}[G]$ is semilocal and every residue field has characteristic~$p$. If $p > 2$, then no residue field of $\mathbb{Z}_{(p)}[G]$ is isomorphic to $\mathbb{F}_2$, so $\mathbb{Z}_{(p)}[G]$ is $2$-good (and clear) by the Chinese Remainder Theorem argument in Case~2 of the proof of Theorem~\ref{thm:oq1-semilocal}.

Now let $p = 2$. Decompose $G = P \times H$, where $P$ is a finite abelian $2$-group and $|H|$ is odd. Since $|H| \in U(\mathbb{Z}_{(2)})$, the element $e_0 := |H|^{-1} \sum_{h \in H} h$ is a central idempotent of $\mathbb{Z}_{(2)}[G]$, giving a ring decomposition
\[
\mathbb{Z}_{(2)}[G] \cong e_0 \mathbb{Z}_{(2)}[G] \times (1 - e_0)\mathbb{Z}_{(2)}[G] \cong \mathbb{Z}_{(2)}[P] \times S[P],
\]
where $S := (1 - e_0)\mathbb{Z}_{(2)}[H]$ (as $e_0 h = e_0$ for all $h \in H$ implies $e_0\mathbb{Z}_{(2)}[H] \cong \mathbb{Z}_{(2)}$). Since $P$ is a finite $2$-group and $\mathbb{Z}_{(2)}$ is local with residue field $\mathbb{F}_2$, the group ring $\mathbb{Z}_{(2)}[P]$ is local~\cite{Nic72, HN01} and hence clear. If $|H| = 1$, then $e_0 = 1$, $S = 0$, and we are done. Suppose $|H| > 1$, so $S[P]$ is a nonzero commutative semilocal ring (as a homomorphic image of $\mathbb{Z}_{(2)}[G]$). Suppose there existed a surjective ring homomorphism $\varphi : S[P] \to \mathbb{F}_2$. Composing $\varphi$ with the projection $\mathbb{Z}_{(2)}[G] \to (1 - e_0)\mathbb{Z}_{(2)}[G] \cong S[P]$ would yield a ring homomorphism $\tilde{\varphi} : \mathbb{Z}_{(2)}[G] \to \mathbb{F}_2$ such that $\tilde{\varphi}(e_0) = 0$. However, for every $h \in H$, $\tilde{\varphi}(h) \in U(\mathbb{F}_2) = \{1\}$, and since $|H|$ is odd, $\tilde{\varphi}(|H|) = \tilde{\varphi}(|H|^{-1}) = 1 \in \mathbb{F}_2$, giving
\[
0 = \tilde{\varphi}(e_0) = \tilde{\varphi}(|H|^{-1}) \sum_{h \in H} \tilde{\varphi}(h) = 1 \cdot |H| = 1 \in \mathbb{F}_2,
\]
a contradiction. Thus every residue field of $S[P]$ has cardinality at least~$3$, so $S[P]$ is $2$-good (and clear) by the Chinese Remainder Theorem argument in Case~2 of the proof of Theorem~\ref{thm:oq1-semilocal}. Consequently, $\mathbb{Z}_{(2)}[G]$ is clear.
\end{proof}

\section{Further Open Problems}

We close by highlighting four natural directions emerging from the results of this paper:
\begin{enumerate}[label=\textup{(\arabic*)}]
    \item \emph{Non-commutative B\'ezout domains:} Does Theorem~\ref{thm:bezout-no-J} extend to non-commutative duo B\'ezout domains or distributive B\'ezout domains? Note that the construction of the non-trivial idempotent $H = A W^{-1}(I_2 - E)U \in A M_2(R)$ in Theorem~\ref{thm:bezout-no-J} does not require commutativity of $R$.
    \item \emph{Dedekind domains with non-trivial class group:} Does there exist a Dedekind domain $R$ with non-trivial ideal class group (such as $\mathbb{Z}[\sqrt{-5}]$) for which $M_2(R)$ is clear without being $2$-good?
    \item \emph{Strongly clear rings:} Call $R$ \emph{strongly clear} if every $a \in R$ admits a decomposition $a = r + u$ with $r \in \Ureg(R)$, $u \in U(R)$, and $ru = ur$. For example, $M = \begin{pmatrix} 0 & -2 \\ 1 & 1 \end{pmatrix} \in M_2(\mathbb{Z}_{(2)})$ is both clean and $2$-good, yet fails to be strongly clear (its centralizer $\mathbb{Z}_{(2)}[M]$ is an integral domain whose reduction modulo $2$ is $\mathbb{F}_2 \times \mathbb{F}_2$). Characterize strongly clear $2 \times 2$ matrices over commutative local rings.
    \item \emph{Sum of clear ideals:} Is the sum $P_1 + P_2$ of two clear ideals in an arbitrary ring $T$ again a clear ideal (which would guarantee the existence of a largest clear ideal, or ``clear radical'')?
\end{enumerate}

\section*{Acknowledgements}

This paper is dedicated to the cherished memory of Professor Bohdan Volodymyrovych Zabavsky (August~19, 1957 -- August~1, 2020), Doctor of Physical and Mathematical Sciences, Head of the Department of Algebra and Logic, and Honored Professor of the Ivan Franko National University of Lviv. His pioneering work on the diagonal reduction of matrices over rings and the theory of B\'ezout and elementary divisor domains laid the foundation for the study of clear elements and clear rings, and the open questions posed in our joint paper~\cite{ZDR21} directly inspired the results presented here. The author gratefully acknowledges his inspiring scientific legacy, generous mentorship, and lasting contribution to ring theory.

\end{document}